\documentclass[]{article}

\usepackage{amsmath}
\usepackage{authblk}

\usepackage{amssymb}
\usepackage{amsfonts}
\usepackage{amsthm}
\usepackage{mathtools}

\newtheorem{theorem}{Theorem}[section]
\newtheorem{proposition}[theorem]{Proposition}
\newtheorem{lemma}[theorem]{Lemma}
\newtheorem{corollary}[theorem]{Corollary}
\theoremstyle{remark}
\newtheorem*{remark}{Remark}
\theoremstyle{definition}

\numberwithin{equation}{section}

\DeclarePairedDelimiter\abs{\lvert}{\rvert}
\DeclarePairedDelimiter\norm{\lVert}{\rVert}
\DeclarePairedDelimiter\alsc{\langle}{\rangle_\alpha}

\newcommand{\E}{\mathbb{E}}
\newcommand{\Y}{\mathbb{Y}}
\renewcommand{\P}{\mathbb{P}}
\newcommand{\J}[1]{J_{#1}^{(\alpha)}}
\newcommand{\A}{\mathcal{A}^\alpha_\lambda(n)}
\newcommand{\R}{\mathbb{R}}
\newcommand{\N}{\mathbb{N}}
\newcommand{\Z}{\mathbb{Z}}
\newcommand{\C}{\mathbb{C}}
\newcommand{\T}{\mathbb{T}}

\newcommand{\normHT}[2]{\norm{#2}_{\dot{H}_{#1}(\T)}}
\newcommand{\normHR}[2]{\norm{#2}_{\dot{H}_{#1}(\R)}}

\DeclareMathOperator{\supp}{supp}

\newcommand\blfootnote[1]{%
  \begingroup
  \renewcommand\thefootnote{}%
  \footnote{#1}%
  \addtocounter{footnote}{-1}%
  \endgroup
}

\title{Asymptotics of Expectations of Multiplicative Functionals and Lower Bounds on the Rate of Convergence in the Central Limit Theorem for the Sine-$\beta$ Process}
\date{}
\author[2]{Alexander I. Bufetov}
\author[1, 2, 3]{Sergei M. Gorbunov}
\affil[1]{\small Institute for System Programming of the Russian Academy of Sciences, Moscow, Russia}
\affil[2]{Steklov Mathematical Institute of Russian Academy of Sciences, Moscow, Russia}
\affil[3]{Moscow Institute of Physics and Technology, Dolgoprudny, Moscow Region, Russia}

\begin{document}
\maketitle
\begin{abstract}
\blfootnote{This work was supported by
Ministry of Science and Higher Education of the Russian Federation (Grant No. 075-15-2024-529)}
We study the asymptotics of the expectations of multiplicative functionals under the circular $\beta$-ensemble and the sine-$\beta$ process for $\beta<2$. For the former ensemble, we derive the asymptotic expansion in the inverse powers of the number of particles. The coefficients of this expansion are expressed as expectations of certain functions with respect to Jack measures on partitions.

The scaling limits of our results for the finite-particle ensemble yield the optimal convergence rate of averages of multiplicative functionals associated with $f(\cdot/R)$ under the sine-$\beta$ process in the large $R$ limit. Under additional regularity assumptions, we find the representation of these expectations as the sums of terms of orders $R^{-l}$.

 Finally, for $\beta<2$, we obtain a lower bound on the rate of convergence in the Kolmogorov--Smirnov metric of additive functionals of the Sine-$\beta$ process associated with a sufficiently smooth function $f(\cdot/R)$ as $R\to\infty$.
\end{abstract}

\section{Introduction and statement of results}
The sine-$\beta$ process is a point process on the real line that arises as the scaling limit of the circular $\beta$-ensembles defined by
\[
d\P_{\beta}^n(\theta_1, \ldots, \theta_n) = Z_{n, \beta}^{-1}\prod_{1\le l< m\le n}\abs{e^{i\theta_l}-e^{i\theta_m}}^\beta\prod_{k=1}^nd\theta_k, \quad \theta_j\in(-\pi, \pi),
\]
where $Z_{n, \beta}$ is the normalization constant. Under the rescaling $\theta_j\mapsto n\theta_j$, this sequence of point processes on the real line converges weakly on the configuration space equipped with the vague topology. We denote the limit --- the sine-$\beta$ process --- by $\P_\beta$ \cite{VV_09, KS_09}. Throughout this paper we assume that $\beta<2$. It will be convenient to work with a stronger form of convergence of the circular $\beta$-ensembles to the sine-$\beta$ process.

\begin{proposition}\label{cbe_to_sine}
Let $\beta<2$. For every compactly supported continuous function $h$ on the real line, we have
\[
\lim_{n\to\infty}\E_\beta^n\left\{\prod_{j=1}^n e^{h(n\theta_j)}\right\} = \E_\beta\left\{ \prod_{x\in X}e^{h(x)}\right\}.
\]
\end{proposition}
\begin{remark}
Since no two distinct point processes can have the same expectation on the right-hand side for every continuous function $h$, this proposition characterizes the sine-$\beta$ process $\P_\beta$.
\end{remark}

Killip and Stoiciu proved the proposition above for all $\beta$ and smooth nonpositive functions $h$; see \cite[Theorem 1.7]{KS_09}. The second author proved it in its present form; see \cite[Proposition 1.5]{G_25}. 

We now turn to the statement of our main result. We use the following convention for the Fourier transform:
\[
\hat{f}(\omega) = \frac{1}{2\pi}\int_\R f(x)e^{-ix\omega}d\omega.
\]
We define the Sobolev seminorm of order $p$ by
\[
\normHR{p}{f}^2 = \int_\R \abs{\lambda}^{2p}\abs{\hat{f}(\lambda)}^2d\lambda.
\]
The Sobolev space $H_p(\R)$ of order $p>0$ is the Hilbert space of square-integrable functions with finite seminorm $\normHR{p}{\cdot}$, equipped with the norm
\[
\norm{f}_{H_p(\R)}^2 = \norm{f}_{L_2(\R)}^2+\normHR{p}{f}^2.
\]

\begin{theorem}\label{sine_beta_rate}
For $\beta<2$ and $f\in H_{3/2}(\R)$, we have the asymptotic formula
\begin{equation}\label{eq:sine_beta_rate}
\E_\beta\left\{\exp\left(\sum_{x\in X}f(x/R) - \E_\beta\left[ \sum_{x\in X}f(x/R)\right]\right)\right\} 
= e^{\frac{2}{\beta}\int_0^\infty \omega\hat{f}(\omega)\hat{f}(-\omega)d\omega}(1- \frac{1}{R}\sigma_1^\R(f)) + \mathcal{R}_R^\R(f),
\end{equation}
where the correction term is given by
\[
\sigma_1^\R(f) = \frac{2(2-\beta)}{\beta^2}\int_0^\infty \omega^2\hat{f}(\omega)\hat{f}(-\omega)d\omega,
\]
and the remainder satisfies the bound
\begin{equation}\label{eq:limiting_est}
\abs{\mathcal{R}^\R_R(f)} \le \frac{16(4+3\beta^2-2\beta)}{R^2\beta^4}\left(\normHR{3/2}{f}^2 + \normHR{1}{f}^4\right)e^{\frac{2}{\beta}\normHR{1/2}{f}^2}.
\end{equation}
\end{theorem}
\begin{remark}
The remainder bound \eqref{eq:limiting_est} is sharp in general; see Theorem \ref{sine_expansion}. Note that for a real-valued function $f$, the correction term can be expressed in terms of the Sobolev seminorm as
\[
\sigma_1^\R(f) = \frac{2-\beta}{\beta^2}\normHR{1}{f}^2,
\]
which follows from the identity $\hat{f}(-\omega) = \overline{\hat{f}(\omega)}$. Thus the correction is nonzero for every nonconstant real-valued function.
\end{remark}

Setting $\beta=2$, we see that the correction $\sigma_1^\R(f)$ vanishes. Let us examine this case in more detail.
For $\beta=2$, the Sine-$\beta$ process is a determinantal point process with the kernel
\[
K_\mathcal{S}(x, y) = \frac{\sin\pi(x-y)}{\pi(x-y)}.
\]
In this case, there is an exact formula \cite{B_24} for the expectations of multiplicative functionals, obtained as the scaling limit of the Borodin--Okounkov formula. This formula yields the following result \cite{B_25}.
\begin{theorem}\label{sine_rate}
Suppose that a square-integrable function $f$ on the real line admits an analytic continuation to a strip $\{\abs{\Im z}<\delta\}$, $\delta>0$, whose restriction to each horizontal line in the strip belongs to $H_{1/2}(\R)$. Then the convergence is exponentially fast:
\[
\E_2\left\{\exp\left(\sum_{x\in X}f(x/R) - \E_2\left[ \sum_{x\in X}f(x/R)\right]\right)\right\} = \exp\left(\int_0^\infty \omega\hat{f}(\omega)\hat{f}(-\omega)d\omega\right) + O(e^{-\varepsilon R})
\]
for every $0<\varepsilon<\delta$ as $R\to \infty$.
\end{theorem}
By Theorem \ref{sine_beta_rate}, the expectations of multiplicative functionals fail to converge exponentially fast for $\beta$ arbitrarily close to $2$ from below, even for functions holomorphic in a strip, whereas exponential convergence does hold for $\beta=2$.

Theorem \ref{sine_beta_rate} is the continuous analogue of a result for the circular $\beta$-ensemble and follows by taking the large $n$ limit. Introduce the discrete analogue of the Sobolev seminorm. For a function $g$ on the unit circle, we use the following notation for its Fourier coefficients:
\[
\hat{g}_j = \frac{1}{2\pi}\int_{-\pi}^\pi g(e^{i\theta})e^{-ij\theta}d\theta, \quad g(e^{i\theta}) = \sum_{j\in\Z}\hat{g}_je^{ij\theta}d\theta.
\]
The Sobolev seminorm of order $p>0$ is defined by
\[
\normHT{p}{g}^2 = \sum_{j\in\Z}\abs{j}^{2p}\abs{\hat{g}_j}^2.
\]
The Sobolev space $H_p(\T)$ of order $p>0$ is the Hilbert space of square-integrable functions on the circle $\T$ with finite seminorm $\normHT{p}{\cdot}$, equipped with the norm
\[
\norm{g}_{H_p(\T)}^2 = \norm{g}_{L_2(\T)}^2+\normHT{p}{g}^2.
\]
Theorem \ref{sine_beta_rate} follows from the next result for the circular $\beta$-ensemble.

\begin{theorem}\label{cbe_rate}
For $\beta<2$ and $g\in H_{3/2}(\T)$, we have the asymptotic formula
\begin{equation}\label{eq:cbe_rate}
e^{-n\hat{g}_0}\E_{\beta}^n\left\{\prod_{j=1}^ne^{g(\theta_j)}\right\} =  e^{\frac{2}{\beta}\sum_{k\ge 1}k\hat{g}_k\hat{g}_{-k}}\left\{1-\frac{1}{n}\sigma_1^\T(g)\right\} + \mathcal{R}_n^\T(g),
\end{equation}
where the correction term is given by
\[
\sigma_1^\T(g) = \frac{2(2-\beta)}{\beta^2}\sum_{j=1}^\infty j^2\hat{g}_j\hat{g}_{-j},
\]
and the remainder satisfies the bound
\begin{equation}\label{eq:cbe_rate_est}
\abs{\mathcal{R}_n^\T(g)} \le \frac{16(4+3\beta^2-2\beta)}{\beta^4n^2}\left(\normHT{3/2}{g}^2 + \normHT{1}{g}^4\right)e^{\frac{2}{\beta}\normHT{1/2}{g}^2}.
\end{equation}
\end{theorem}
Theorem \ref{cbe_rate} is surprising in light of what is known about the $\beta=2$ case. Johansson \cite[Proposition 2.10]{J_97} proved the bound
\[
\abs*{e^{-n\hat{g}_0}\E_{2}^n\left\{\prod_{j=1}^ne^{g(\theta_j)}\right\} - e^{\sum_{k\ge 1}k\hat{g}_k\hat{g}_{-k}}}\le C n^{-\delta n}
\]
for some constants $C, \delta$ and for functions that are polynomials in $e^{\pm i\theta}$. It follows from Theorem \ref{cbe_rate} that convergence is not superexponential for any $\beta<2$. Thus, unlike the leading asymptotic term, the correction does not depend continuously on $\beta$ at $\beta=2$.

The regularity assumption of order $3/2$ in Theorems \ref{sine_beta_rate} and \ref{cbe_rate} is needed to bound the remainders $\mathcal{R}_R^\R$ and $\mathcal{R}_n^\T$. The leading term and the correction require only regularity of order $1$. Using Theorems \ref{sine_beta_rate} and \ref{cbe_rate}, we can bound $\mathcal{R}_R^\R$ and $\mathcal{R}_n^\T$ in a different way, without assuming regularity of order $3/2$, and thus show that regularity of order $1$ suffices to establish the rate of decay of the leading correction.

\begin{theorem}\label{full_reg_rate}
For $\beta<2$ and functions $f\in H_1(\R)$ and $g\in H_1(\T)$, we have the asymptotic formulas
\[
\E_\beta\left\{\exp\left(\sum_{x\in X}f(x/R) - \E_\beta\left[ \sum_{x\in X}f(x/R)\right]\right)\right\} 
= e^{\frac{2}{\beta}\int_0^\infty \omega\hat{f}(\omega)\hat{f}(-\omega)d\omega}(1- \frac{1}{R}\sigma_1^\R(f)) + o(R^{-1}),
\]
\[
e^{-n\hat{g}_0}\E_{\beta}^n\left\{\prod_{j=1}^ne^{g(\theta_j)}\right\} =  e^{\frac{2}{\beta}\sum_{k\ge 1}k\hat{g}_k\hat{g}_{-k}}\left\{1-\frac{1}{n}\sigma_1^\T(g)\right\} + o(n^{-1})
\]
as $R\to\infty$ and $n\to\infty$, respectively.
\end{theorem}

It was shown in \cite{G_25} that the additive functionals $\sum_{x\in X}f(x/R)$ of the Sine-$\beta$ process associated with a function $f\in H_{1/2}(\R)$ converge, after centering, to a Gaussian distribution for $\beta\le 2$. If $f$ belongs to $H_1(\R)$, then convergence in the Kolmogorov--Smirnov metric holds at the rate $(\log R)^{-1/2}$. Theorem \ref{full_reg_rate} yields a lower bound on this rate of convergence.

The Kolmogorov--Smirnov distance \cite{K_33} between real-valued random variables $X, Y$ is the supremum of the absolute difference between their distribution functions $F_X$ and $F_Y$:
\[
d_{KS}(X, Y) = \sup_{x\in \R}\abs{F_X(x)-F_Y(x)}.
\]
Let $\mathcal{N}$ denote a standard normal random variable. Suppose that $f\in H_1(\R)$ is real-valued and normalized by the condition
\[
\int_0^\infty \omega\hat{f}(\omega)\hat{f}(-\omega)d\omega = \frac{\beta}{4}.
\]
In \cite[Corollary 1.7]{G_25}, the following bound was proved for $\beta\le 2$:
\[
d_{KS}\left(\sum_{x\in X}f(x/R) - \E_\beta \left\{\sum_{x\in X}f(x/R)\right\}, \mathcal{N}\right)\le \frac{C}{\sqrt{\log R}}
\]
for some constant $C$ depending on the function $f\in H_1(\R)$. Note that for $\beta=2$, convergence in distribution itself was first established by Soshnikov \cite{S_00}. 

For $\beta<2$, the asymptotic formula in Theorem \ref{sine_beta_rate} contains a new term $\sigma_1^\R(f)$ that is absent when $\beta=2$. The presence of the term $\sigma_1^\T(f)$ leads to slow convergence of the additive functionals in the central limit theorem. In particular, Theorem \ref{full_reg_rate} yields a lower bound on the Kolmogorov--Smirnov distance between the additive functionals and their Gaussian limit.

\begin{corollary}\label{lower_ks_estimate}
Let $\beta<2$. For every real-valued function $f\in H_1(\R)$ normalized by the formula
\[
\int_0^\infty \omega\hat{f}(\omega)\hat{f}(-\omega)d\omega = \frac{\beta}{4},
\]
 there exists a constant $c$ such that for all sufficiently large $R$ we have
\[
d_{KS}\left(\sum_{x\in X}f(x/R) - \E_\beta \left\{\sum_{x\in X}f(x/R)\right\}, \mathcal{N}\right)\ge \frac{c}{R\sqrt{\log R}}.
\]
\end{corollary}

\subsection{Acknowledgments}
The authors are winners of the BASIS Foundation Competition and is deeply grateful to the Jury
and the sponsors. The second author is a winner of the all-Russia mathematical August Moebius contest of graduate and undergraduate student papers and thanks the jury and the board for the high praise of his work.

\section{Proof of Theorem \ref{sine_beta_rate} from Theorem \ref{cbe_rate}}

Before deriving Theorem \ref{sine_beta_rate} from Theorem \ref{cbe_rate}, we adopt the following convention. We identify a function $f$ on the real line supported in the interval $(-\pi, \pi)$ with the function on the circle defined by
 $$f(e^{i\theta}) = f(\theta), \quad \theta\in(-\pi, \pi).$$
 We write $\hat{f}_j$ for its Fourier coefficients on $\T$ and $\hat{f}(\omega)$ for its Fourier transform if $f$ is considered on $\R$. These quantities are related by
\[
\hat{f}_j = \hat{f}(j).
\]
Note that if $\supp f$ is compact, then the support of $f(n\cdot)$ lies in $(-\pi, \pi)$ for all sufficiently large $n$. We now turn to the proof of Theorem \ref{cbe_rate}.

First suppose that $\supp f$ is compact and that the function itself is smooth. We substitute $f(n\cdot)$ into the formula \eqref{eq:cbe_rate} and take the limit $n\to\infty$. By Proposition \ref{cbe_to_sine}, the expectation on the left-hand side has the limit
\[
\lim_{n\to\infty} \E^n_\beta\left\{\prod_{j=1}^n e^{f(n\theta_j)}\right\} = \E_\beta\left\{\prod_{x\in X}e^{f(x)}\right\}.
\]
 The convergence of the exponent on the left-hand side of \eqref{eq:cbe_rate} follows from the chain of equalities
\[
\lim_{n\to\infty}n\widehat{f(n\cdot)}_0 = \lim_{n\to\infty}\frac{n}{2\pi}\int_{-\pi}^\pi f(n\theta)d\theta = \lim_{n\to\infty}\frac{1}{2\pi}\int_{-\pi n}^{\pi n}f(x)dx = \frac{1}{2\pi}\int_\R f(x)dx = \E_\beta \sum_{x\in X}f(x).
\]
Thus the left-hand side of the formula \eqref{eq:cbe_rate} converges to the left-hand side of the formula \eqref{eq:sine_beta_rate} with $R=1$.

Next we consider the limit of the right-hand side. Since $f$ is smooth and compactly supported, its Fourier transform is smooth and decays faster than any inverse power. This gives the last equality in the chain
\[
\lim_{n\to\infty}\sum_{j\ge 1}j\widehat{f(n\cdot)}_{j}\widehat{f(n\cdot)}_{-j} = \lim_{n\to\infty}\frac{1}{n}\sum_{j\ge 1}\frac{j}{n}\hat{f}(j/n)\hat{f}(j/n) = \int_0^\infty\omega\hat{f}(\omega)\hat{f}(-\omega)d\omega.
\]
Similarly, for the leading correction we obtain
\begin{align*}
\lim_{n\to\infty}\frac{1}{n}\sigma_1^\T(f(n\cdot)) = \lim_{n\to\infty}\frac{2(2-\beta)}{\beta^2}\frac{1}{n}\sum_{j=1}^\infty \left(\frac{j}{n}\right)^2\hat{f}\left(\frac{j}{n}\right)\hat{f}\left(-\frac{j}{n}\right) \\= \frac{2(2-\beta)}{\beta^2}\int_0^\infty \omega^2\hat{f}(\omega)\hat{f}(-\omega)d\omega = \sigma_1^\R(f)
\end{align*}
and for the Sobolev seminorm we obtain
\begin{equation}\label{eq:sobolev_scaling}
\begin{aligned}
\lim_{n\to\infty}\frac{1}{n^{2p-1}}\normHT{p}{f(n\cdot)}^2 = \lim_{n\to\infty}\frac{1}{n^{2p-1}}\sum_{j\in \Z}\abs{j}^{2p}\frac{1}{n^2}\abs*{\hat{f}\left(\frac{j}{n}\right)}^2 \\= \lim_{n\to\infty}\frac{1}{n}\sum_{j\in\Z}\abs*{\frac{j}{n}}^{2p}\abs*{\hat{f}\left(\frac{j}{n}\right)}^2 = \int_\R\abs{\omega}^{2p}\abs{\hat{f}(\omega)}^2d\omega
\end{aligned}
\end{equation}
for $p\ge 1/2$.

The preceding calculations show that all terms in \eqref{eq:cbe_rate} for the function $f(n\cdot)$ converge as $n\to\infty$. Moreover, we have found the limits of all terms except the remainder $\mathcal{R}_n^\T$. This remainder converges to the term $\mathcal{R}_R^\R(f)$ in \eqref{eq:sine_beta_rate} with $R=1$. Thus it remains to prove the bound
\begin{equation}\label{eq:scaling_lim_estimate}
\abs*{\lim_{n\to\infty}\mathcal{R}_n^\T(f(n\cdot))} = \abs{\mathcal{R}_1^\R(f)} \le \frac{16(4+3\beta^2-2\beta)}{\beta^4}\left(\normHR{3/2}{f}^2 + \normHR{1}{f}^4\right)e^{\frac{2}{\beta}\normHR{1/2}{f}^2}.
\end{equation}
Formula \eqref{eq:sine_beta_rate} for general $R$ follows from the identities
\begin{gather*}
\int_0^\infty \omega R\hat{f}(R\omega)R\hat{f}(-R\omega)d\omega = \int_0^\infty \omega\hat{f}(\omega)\hat{f}(-\omega)d\omega,\\
\sigma_1^\R(f(\cdot/R)) = \frac{2(2-\beta)}{\beta^2}\int_0^\infty \omega^2 R\hat{f}(R\omega)R\hat{f}(-R\omega)d\omega =  \frac{2(2-\beta)}{\beta^2}\frac{1}{R}\int_0^\infty \omega^2 \hat{f}(\omega)\hat{f}(-\omega)d\omega = \frac{1}{R}\sigma_1^\R(f),\\
\normHR{p}{f(\cdot/R)}^2 = \int_\R \abs{\omega}^{2p} R^2\abs{\hat{f}(R\omega)}^2d\omega = \frac{1}{R^{2p-1}}\int_\R \abs{\omega}^{2p} \abs{\hat{f}(\omega)}^2d\omega = \frac{1}{R^{2p-1}}\normHR{p}{f}^2.
\end{gather*}

Finally, the desired bound \eqref{eq:scaling_lim_estimate} follows by taking the limit $n\to\infty$ in the inequality \eqref{eq:cbe_rate_est}. The limit of the right-hand side of that inequality follows from the formula \eqref{eq:sobolev_scaling}.

We treat the case of an arbitrary function $f\in H_{3/2}(\R)$ by extending the result by continuity in the space $H_{3/2}(\R)$. The leading term and the correction $\sigma_1^\R(f)$ on the right-hand side of the formula \eqref{eq:sine_beta_rate}, as well as the right-hand side of the formula \eqref{eq:limiting_est}, are continuous with respect to the Sobolev norm $\norm{\cdot}_{H_{3/2}(\R)}$. The continuity of the left-hand side of \eqref{eq:sine_beta_rate} follows from the next proposition, proved in \cite[Lemma 3.4]{G_25}.
\begin{proposition}\label{mult_continuity}
The expectation
\[
 \E_\beta\left\{\exp\left(\sum_{x\in X}f(x/R) - \E_\beta\left[ \sum_{x\in X}f(x/R)\right]\right)\right\} 
\]
is continuous with respect to the Sobolev seminorm $\normHT{1/2}{f}$ of order $1/2$.
\end{proposition}

Thus the identity \eqref{eq:sine_beta_rate} and the bound \eqref{eq:limiting_est} extend by continuity to all functions $f\in H_{3/2}(\R)$. This completes the derivation of Theorem \ref{sine_beta_rate} from Theorem \ref{cbe_rate}. We now turn to the proof of Theorem \ref{cbe_rate}.

\section{Jack polynomials, the Cauchy identity, and its derivatives}
The main result of this section is Proposition \ref{cauchy}. We will use it together with Theorem \ref{gessel_expansion} to derive the formula for the correction and the bound \eqref{eq:cbe_rate_est}; see Section \ref{cbe_proof} and Lemma \ref{second_sum_est}.

Recall that a partition is a nonincreasing sequence of nonnegative integers that is eventually zero. For a partition $\lambda$, we denote by $\abs{\lambda}$ its size, that is, the sum of all its parts $\lambda_j$, $j\in\N$. We write $l(\lambda)$ for the number of nonzero parts.

Partitions index bases of the algebra of symmetric functions $\Lambda$. For our purposes, it is most convenient to view $\Lambda$ as the polynomial ring in countably many variables:
\[
\Lambda := \C[p_1, p_2, \ldots].
\]
To define Jack polynomials, however, we need to identify such polynomials with formal series of bounded degree in countably many variables $\{y_j\}_{j\in\N}$ that are invariant under permutations of the variables. We do so by means of the substitution
\[
p_k(y_1, y_2, \ldots) = \sum_{j\in\N}y_j^k.
\]
Conversely, any formal series of bounded degree in countably many variables $\{y_j\}_{j\in\N}$ that is invariant under permutations of the $y_j$ can be identified with an element of $\Lambda$. We need this identification only to define Jack polynomials and will not use it again. We set $p_0=1$ and denote products of power sums by
\[
p_\lambda = \prod_{j=1}^\infty p_{\lambda_j}.
\]
On the algebra of symmetric functions $\Lambda$, we define an inner product by
\[
\alsc{p_\lambda, p_\mu} = \delta_{\lambda\mu}z_\lambda \alpha^{l(\lambda)}, \quad z_\lambda = \frac{\abs{\lambda}!}{C_\lambda},
\]
where $C_\lambda$ is the number of elements in the conjugacy class of the symmetric group corresponding to the partition $\lambda$. 

We now define the Jack polynomials $\J{\lambda}$. They are indexed by a partition $\lambda$ and a positive parameter $\alpha>0$. Jack polynomials are characterized by two properties. First, they are orthogonal with respect to the inner product $\alsc{\cdot, \cdot}$. Second, the transition matrix to the basis of monomial symmetric functions is upper triangular in the following sense. For a partition $\lambda = (\lambda_1, \ldots, \lambda_k, 0, \ldots)$, the monomial symmetric function $m_\lambda(x_1, x_2, \ldots)$ is the sum
\[
m_\lambda(y_1, y_2, \ldots) = \sum y^{\lambda_1}_{i_1}y^{\lambda_2}_{i_2}\ldots y^{\lambda_k}_{i_k}
\]
over all tuples of pairwise distinct indices $i_1, \ldots i_k$, with each distinct monomial counted only once. The second defining property of Jack polynomials is then the identity
\[
\J{\lambda} = m_\lambda + \sum_{\mu:\mu<\lambda}c_{\lambda\mu}m_\mu,
\]
where $c_{\lambda\mu}$ are constants and $\mu<\lambda$ refers to the dominance order on partitions of a fixed size. The inequality $\nu\le \eta$ between partitions of the same size $\abs{\nu}=\abs{\eta}$ holds if
\[
\sum_{j=1}^k \nu_j \ge \sum_{j=1}^k\eta_j\quad \text{ for all }k\ge 1.
\]
Under the identification introduced at the beginning of this section, the Jack polynomials $\J{\lambda}=\J{\lambda}(p)$ are polynomials in the variables $\{p_j\}_{j\in\N}$. Note that the coefficients of their expansions in the variables $p_j$ are real.

We will not use the above definition directly. We need only two properties of Jack polynomials: the Cauchy identity and their relation to the measure $\P_\beta^n$. The latter is stated in Theorem \ref{gessel_expansion}. The Cauchy identity follows directly from the orthogonality of Jack polynomials (see \cite[Chapter VI, sections 2, 10]{M_79}) and states the equality
\begin{equation}\label{eq:cauchy_identity}
 \sum_{\lambda} \frac{\J{\lambda}(\tilde{p})\J{\lambda}(p)}{\alsc{\J{\lambda}, \J{\lambda}}} = \sum_{\lambda}\frac{p_\lambda \tilde{p}_\lambda}{\alpha^{l(\lambda)}z_\lambda} = \exp\left(\frac{1}{\alpha}\sum_{j=1}^\infty \frac{p_j \tilde{p}_j}{j}\right)
 \end{equation}
of formal power series in the variables $\{p_j, \tilde{p}_j\}_{j\in \N}$.

The Bell polynomials $B_k(x_1, x_2, \ldots, x_k)$, for $k\ge 0$, are polynomials in $k$ variables. They can be defined by their generating function
\[
\exp\left(\sum_{j=1}^\infty x_j\frac{t^j}{j!}\right) = \sum_{k=0}^\infty B_k(x_1, \ldots, x_k)\frac{t^k}{k!}.
\]
We will need the following property. Let $D$ be a differential operator, that is, an operator satisfying the Leibniz rule
\[
D(fg) = gDf+fDg.
\]
Then we have the algebraic identity
\begin{equation}\label{eq:faadibruno}
D^k e^f = e^fB_k(Df, D^2f, \ldots, D^kf).
\end{equation}
 \begin{proposition}\label{cauchy}
 We have the following identities between formal power series
\begin{align*}
 & \sum_{\lambda}\abs{\lambda} \frac{\J{\lambda}(\tilde{p})\J{\lambda}(p)}{\alsc{\J{\lambda}, \J{\lambda}}} = \frac{1}{\alpha}\exp\left(\frac{1}{\alpha}\sum_{j=1}^\infty \frac{p_j \tilde{p}_j}{j}\right)\sum_{j=1}^\infty p_j\tilde{p}_j\\
 & \sum_{\lambda}\abs{\lambda}^2 \frac{\J{\lambda}(\tilde{p})\J{\lambda}(p)}{\alsc{\J{\lambda}, \J{\lambda}}} = \frac{1}{\alpha^2}\exp\left(\frac{1}{\alpha}\sum_{j=1}^\infty \frac{p_j \tilde{p}_j}{j}\right)\left\{\left(\sum_{j=1}^\infty p_j\tilde{p}_j\right)^2 + \alpha\sum_{j=1}^\infty jp_j\tilde{p}_j\right\}
 \end{align*}
 in the variables $\{p_j, \tilde{p}_j\}_{j\in \N}$.
 More generally, we have
 \[
 \sum_{\lambda}\abs{\lambda}^k \frac{\J{\lambda}(\tilde{p})\J{\lambda}(p)}{\alsc{\J{\lambda}, \J{\lambda}}} = \exp\left(\frac{1}{\alpha}\sum_{j=1}^\infty \frac{p_j \tilde{p}_j}{j}\right)B_k(\gamma_1, \ldots, \gamma_k),
 \]
 where $B_k$ is the Bell polynomial and
 \[
 \gamma_l = \frac{1}{\alpha}\sum_{j\ge 1}j^{l-1}p_j\tilde p_j.
 \]
 \end{proposition}
 \begin{remark}
 For the proof of Theorem \ref{cbe_rate}, we need only the first part of the proposition. We will use the general form only in the final section, where we derive a general asymptotic expansion for the expectations of multiplicative functionals in the proof of Theorem \ref{expansion}.
 \end{remark}

 \begin{proof}
 Equip the algebra $\Lambda$ with the grading $\deg p_j = j$. The Jack polynomials are homogeneous with respect to this grading, with $\deg J_\lambda = \abs{\lambda}$. Equality of formal series in $\Lambda$ implies equality of their homogeneous components. In particular, the first equality in the formula \eqref{eq:cauchy_identity} holds when the sums are restricted to partitions of a fixed size $\abs{\lambda}=m$. This gives the identity
 \[
\sum_{\lambda}\abs{\lambda} \frac{\J{\lambda}(\tilde{p})\J{\lambda}(p)}{\alsc{\J{\lambda}, \J{\lambda}}} = \sum_{\lambda}\abs{\lambda}\frac{p_\lambda \tilde{p}_\lambda}{\alpha^{l(\lambda)}z_\lambda}.
\]

The proposition follows by making the substitution $p_j\mapsto q^jp_j$ in the second equality in the formula \eqref{eq:cauchy_identity} and differentiating repeatedly:
\[
\sum_\lambda \abs{\lambda}^k \frac{\J{\lambda}(\tilde{p})\J{\lambda}(p)}{\alsc{\J{\lambda}, \J{\lambda}}}  = \left(q\frac{d}{dq}\right)^k\bigg |_{q=1}\sum_\lambda q^{\abs{\lambda}} \frac{\J{\lambda}(\tilde{p})\J{\lambda}(p)}{\alsc{\J{\lambda}, \J{\lambda}}} =\left(q\frac{d}{dq}\right)^k\bigg |_{q=1}\exp\left(\frac{1}{\alpha}\sum_{j=1}^\infty q^j\frac{p_j \tilde{p}_j}{j}\right).
\] 
Taking $k=1$ gives the first identity in the proposition, and taking $k=2$ gives the second one.

The general formula follows from the identity \eqref{eq:faadibruno} for Bell polynomials.
We substitute $q\frac{d}{dq}$ instead of $D$ and the series $\frac{1}{\alpha}\sum_{j=1}q^j\frac{p_j\tilde{p}_j}{j}$, viewed as a function of $q$, instead of $f$ to obtain
\begin{multline*}
\left(q\frac{d}{dq}\right)^k\bigg |_{q=1}\exp\left(\frac{1}{\alpha}\sum_{j=1}^\infty q^j\frac{p_j \tilde{p}_j}{j}\right) = \exp\left(\frac{1}{\alpha}\sum_{j=1}^\infty q^j\frac{p_j \tilde{p}_j}{j}\right)\\
\times B_k\left(\frac{1}{\alpha}\sum_{j=1}^\infty q^jp_j\tilde p_j, \frac{1}{\alpha}\sum_{j=1}^\infty q^jjp_j\tilde p_j, \ldots, \frac{1}{\alpha}\sum_{j=1}^\infty q^jj^{k-1}p_j\tilde p_j\right),
\end{multline*}
where, on setting $q=1$, the arguments of the Bell polynomial become $\gamma_l$.
 \end{proof}

\section{Proof of Theorem \ref{cbe_rate}}\label{cbe_proof}

\subsection{The circular $\beta$-ensemble and Jack polynomials}

Given Proposition \ref{cauchy}, Theorem \ref{cbe_rate} follows from the generalisation of Gessel's theorem \cite{G_90} that relates the expectations of multiplicative functionals under $\P^n_{\beta}$ and Jack polynomials. Let us recall the latter.

A specialization $\rho$ of the algebra of symmetric functions is an algebra homomorphism $\Lambda\to \C$, which we write as $P\mapsto P(\rho)$ for a symmetric function $P\in\Lambda$. Every specialization $\rho$, by virtue of the isomorphism $\Lambda\cong \C[p_1, p_2, \ldots]$, is determined by its values $\{p_j(\rho)\}_{j\ge 1}$ on the Newton power sums $\{p_j\}_{j\ge 1}$.

From now on, we set $\alpha=2/\beta$. We say that a pair of positive integers $i, j\in\N$ belongs to a partition, writing $(i, j)\in\lambda$, if $j\le \lambda_i$. Geometrically, these pairs are the coordinates of the boxes in the Young diagram of $\lambda$. Introduce the expression
\[
\A = \prod_{(i, j)\in \lambda}\left(1 - \frac{\alpha - 1}{n+j\alpha - i}\right).
\]

\begin{theorem}[{\cite[Theorem 1.2]{G_25}}]\label{gessel_expansion}
  For $g\in H_{1/2}(\T)$ and $\alpha \ge 1$, corresponding to the ensemble parameter $\beta = \frac{2}{\alpha}\le 2$, we have
  \[
    \E_{\beta}^n\left\{\prod_{j=1}^ne^{g(\theta_j)-\hat{g}_0}\right\} = \sum_{\lambda:l(\lambda)\le n} \frac{\J{\lambda}(\rho_-)\J{\lambda}(\rho_+)}{\alsc{\J{\lambda}, \J{\lambda}}}\A,
\]
where the specializations $\rho_\pm$ are defined by
  \[
  p_n(\rho_\pm) = \alpha j\hat{g}_{\pm j},
  \]
  and the series
 \[
 \sum_{\lambda\in\Y} \frac{\J{\lambda}(\rho_-)\J{\lambda}(\rho_+)}{\alsc{\J{\lambda}, \J{\lambda}}}
 \]
 converges absolutely.
\end{theorem}
In \cite{G_25}, the second author used Theorem \ref{gessel_expansion} to obtain an upper bound on the rate of convergence of the expectations of multiplicative functionals. Theorem \ref{sine_beta_rate}, in turn, gives a lower bound on the rate of convergence. More generally, Theorem \ref{gessel_expansion} can be viewed as a generalization of the Borodin--Okounkov formula \cite{BO_00} for Toeplitz determinants.

\subsection{Bounding the remainder in the asymptotic formula}

To obtain the bound \eqref{eq:cbe_rate_est}, we need the following lemma, which we prove using Proposition \ref{cauchy}.
\begin{lemma}\label{second_sum_est}
For $g\in H_{3/2}(\T)$, we have
\[
\sum_{\lambda} \abs{\lambda}^2\frac{\abs{\J{\lambda}(\rho_-)\J{\lambda}(\rho_+)}}{\alsc{\J{\lambda}, \J{\lambda}}} \le \alpha^2e^{\frac{2}{\beta}\normHT{1/2}{g}^2}(\normHT{1}{g}^4+\normHT{3/2}{g}^2).
\]
\end{lemma}
\begin{proof}
We apply the Cauchy--Schwarz inequality:
\[
\sum_{\lambda} \abs{\lambda}^2\frac{\abs{\J{\lambda}(\rho_-)\J{\lambda}(\rho_+)}}{\alsc{\J{\lambda}, \J{\lambda}}} \le \sqrt{\sum_{\lambda} \abs{\lambda}^2\frac{\J{\lambda}(\rho_-)\overline{\J{\lambda}(\rho_-)}}{\alsc{\J{\lambda}, \J{\lambda}}}}\sqrt{\sum_{\lambda} \abs{\lambda}^2\frac{\J{\lambda}(\rho_+)\overline{\J{\lambda}(\rho_+)}}{\alsc{\J{\lambda}, \J{\lambda}}}}.
\]
Note that the specialization
\[
\J{\lambda}\mapsto \overline{\J{\lambda}(\rho_\pm)}
\]
in the sense of Theorem \ref{gessel_expansion} corresponds to the complex conjugates of the Fourier coefficients of $g$. Proposition \ref{cauchy} gives the chain of equalities
\begin{multline*}
\sum_{\lambda} \abs{\lambda}^2\frac{\J{\lambda}(\rho_\pm)\overline{\J{\lambda}(\rho_\pm)}}{\alsc{\J{\lambda}, \J{\lambda}}} = \frac{1}{\alpha^2}\exp\left(\frac{1}{\alpha}\sum_{j=1}^\infty \frac{p_j(\rho_\pm)\overline{p_j(\rho_\pm)}}{j}\right)\left\{\left(\sum_{j=1}^\infty p_j(\rho_\pm)\overline{p_j(\rho_\pm)}\right)^2 + \alpha\sum_{j=1}^\infty jp_j(\rho_\pm)\overline{p_j(\rho_\pm)}\right\} \\= \frac{\alpha}{2}e^{\frac{1}{\beta}\normHT{1/2}{\Re g_\pm}^2}(\alpha\normHT{1}{\Re g_\pm}^4+\normHT{3/2}{\Re g_\pm}^2),
\end{multline*}
where the last expression satisfies the bound
\[
\frac{\alpha}{2}e^{\frac{1}{\beta}\normHT{1/2}{\Re g_\pm}^2}(\alpha\normHT{1}{\Re g_\pm}^4+\normHT{3/2}{\Re g_\pm}^2)
\le \alpha^2e^{\frac{2}{\beta}\normHT{1/2}{g}^2}(\normHT{1}{g}^4+\normHT{3/2}{g}^2).
\]
This proves the lemma.
\end{proof}

\begin{proof}[Proof of Theorem \ref{cbe_rate}]

We split the sum in Theorem \ref{gessel_expansion} into a sum over short partitions and a sum over long partitions:
\begin{align*}
\E_{2/\alpha}^n\left\{\prod_{j=1}^ne^{g(\theta_j)-\hat{g}_0}\right\} = Z_{\le n/2} + Z_{\ge n/2},&\\
Z_{\le n/2} = \sum_{\lambda:l(\lambda)\le \lfloor n/2\rfloor} \frac{\J{\lambda}(\rho_-)\J{\lambda}(\rho_+)}{\alsc{\J{\lambda}, \J{\lambda}}}\A,&\\
Z_{\ge n/2} = \sum_{\lambda:\lfloor n/2\rfloor<l(\lambda)\le n} \frac{\J{\lambda}(\rho_-)\J{\lambda}(\rho_+)}{\alsc{\J{\lambda}, \J{\lambda}}}\A.&
\end{align*}

\subsection{Bounding the sum over long partitions}

We first bound the sum $Z_{\ge n/2}$ over long partitions. We have
\begin{multline}\label{eq:high_est}
Z_{\ge n/2} \le \sum_{\lambda:\lfloor n/2\rfloor<l(\lambda)\le n} \frac{\abs{\J{\lambda}(\rho_-)\J{\lambda}(\rho_+)}}{\alsc{\J{\lambda}, \J{\lambda}}} \le \frac{4}{n^2}\sum_{\lambda:\lfloor n/2\rfloor<l(\lambda)\le n} \abs{\lambda}^2\frac{\abs{\J{\lambda}(\rho_-)\J{\lambda}(\rho_+)}}{\alsc{\J{\lambda}, \J{\lambda}}}\\ \le \frac{4}{n^2}\sum_{\lambda} \abs{\lambda}^2\frac{\abs{\J{\lambda}(\rho_-)\J{\lambda}(\rho_+)}}{\alsc{\J{\lambda}, \J{\lambda}}}, 
\end{multline}
where the first inequality follows from the bound $\A\le 1$ and the second from the inequalities $\abs{\lambda}\ge l(\lambda)\ge \lfloor n/2\rfloor$ over the range of summation.

\subsection{Bounding the sum over short partitions}

To analyze the sum over short partitions, we use the fact that the coefficient $\A$ is, by definition, a product of the form
\[
\prod_{j=1}^\infty (1-a_j), \quad a_j\in[0, 1).
\]
We can approximate such a product in terms of the sum of the $a_j$ by the inequality
\begin{equation}\label{eq_coeff_est}
\abs*{\prod_{j=1}^\infty (1-a_j)-1+\sum_{j=1}^\infty a_j}\le \left\{\sum_{j=1}^\infty a_j\right\}^2.
\end{equation}
Direct substitution gives
\[
\abs*{\A - 1 - (\alpha-1)\sum_{(i, j)\in \lambda}\frac{1}{n+j\alpha-i}} \le (\alpha-1)^2\left(\sum_{(i, j)\in \lambda}\frac{1}{n+j\alpha-i}\right)^2,
\]
where, for $l(\lambda) \le n/2$, we can bound the right-hand side using
\[
\left(\sum_{(i, j)\in \lambda}\frac{1}{n+j\alpha-i}\right)^2 \le 4\frac{\abs{\lambda}^2}{n^2},
\]
since the denominator of each summand exceeds $n/2$. Next, we approximate the sum over the boxes of the diagram in terms of the size of the partition using the inequality
\[
\abs*{\sum_{(i, j)\in \lambda}\frac{1}{n+j\alpha-i}-\frac{\abs{\lambda}}{n}} \le \abs*{\sum_{(i, j)\in \lambda}\frac{i-j\alpha}{n(n+j\alpha-i)}} \le 2\frac{\abs{\lambda}^2}{n^2}.
\]
These calculations yield the bound
\[
\abs*{\A - 1 - (\alpha-1)\frac{\abs{\lambda}}{n}} \le 2(\alpha-1)(2\alpha-1)\frac{\abs{\lambda}^2}{n^2}.
\]

Applying this bound to each term in the sum $Z_{\le n/2}$, we obtain
\begin{align*}
\abs*{Z_{\le n/2} - \sum_{\lambda:l(\lambda)\le \lfloor n/2\rfloor} \frac{\J{\lambda}(\rho_-)\J{\lambda}(\rho_+)}{\alsc{\J{\lambda}, \J{\lambda}}} - \frac{\alpha-1}{n}\sum_{\lambda:l(\lambda)\le \lfloor n/2\rfloor} \abs{\lambda}\frac{\J{\lambda}(\rho_-)\J{\lambda}(\rho_+)}{\alsc{\J{\lambda}, \J{\lambda}}}}& \\
\le \frac{2(\alpha-1)(2\alpha-1)}{n^2}\sum_{\lambda} \abs{\lambda}^2\frac{\abs{\J{\lambda}(\rho_-)\J{\lambda}(\rho_+)}}{\alsc{\J{\lambda}, \J{\lambda}}}&.
\end{align*}
Arguing as in \eqref{eq:high_est} and using the inequality $\frac{2\abs{\lambda}}{n}\ge 1$ for partitions of length $l(\lambda)\ge \lfloor n/2\rfloor$, we can replace the sums on the left-hand side by sums over all partitions using the bounds
\begin{align*}
\abs*{\sum_{\lambda:l(\lambda)\le \lfloor n/2\rfloor} \frac{\J{\lambda}(\rho_-)\J{\lambda}(\rho_+)}{\alsc{\J{\lambda}, \J{\lambda}}} - \sum_{\lambda} \frac{\J{\lambda}(\rho_-)\J{\lambda}(\rho_+)}{\alsc{\J{\lambda}, \J{\lambda}}}}\le \frac{4}{n^2}\sum_{\lambda} \abs{\lambda}^2\frac{\abs{\J{\lambda}(\rho_-)\J{\lambda}(\rho_+)}}{\alsc{\J{\lambda}, \J{\lambda}}}&,\\
\abs*{\sum_{\lambda:l(\lambda)\le \lfloor n/2\rfloor} \abs{\lambda}\frac{\J{\lambda}(\rho_-)\J{\lambda}(\rho_+)}{\alsc{\J{\lambda}, \J{\lambda}}} - \sum_{\lambda} \abs{\lambda}\frac{\J{\lambda}(\rho_-)\J{\lambda}(\rho_+)}{\alsc{\J{\lambda}, \J{\lambda}}}}\le \frac{2}{n}\sum_{\lambda} \abs{\lambda}^2\frac{\abs{\J{\lambda}(\rho_-)\J{\lambda}(\rho_+)}}{\alsc{\J{\lambda}, \J{\lambda}}}&.
\end{align*}
Proposition \ref{cauchy} gives formulas for the sums over all partitions. Applying it with the specializations from Theorem \ref{gessel_expansion}, we obtain
\[
Z_{\le n/2} = e^{\frac{2}{\beta}\sum_{k\ge 1}k\hat{g}_k\hat{g}_{-k}}\left\{1-\frac{1}{ n}\sigma_1^\T(g)\right\} + O_1,
\]
where the remainder satisfies the bound
\[
\abs{O_1} \le \left(\frac{4}{n^2} + \frac{2(2-\beta)}{n^2\beta} + \frac{2(2-\beta)(4-\beta)}{\beta^2n^2}\right)\sum_{\lambda} \abs{\lambda}^2\frac{\abs{\J{\lambda}(\rho_-)\J{\lambda}(\rho_+)}}{\alsc{\J{\lambda}, \J{\lambda}}},
\]
obtained by combining the three approximations above.

\subsection{Completion of the proof}

Thus, in the notation of Theorem \ref{cbe_rate}, we have proved the bound
\[
\mathcal{R}_n^\T(g) \le O_1+Z_{\ge n/2} \le \frac{4}{n^2}\frac{4+3\beta^2-2\beta}{\beta^2}\sum_{\lambda} \abs{\lambda}^2\frac{\abs{\J{\lambda}(\rho_-)\J{\lambda}(\rho_+)}}{\alsc{\J{\lambda}, \J{\lambda}}}.
\]
 To complete the proof, it remains to apply Lemma \ref{second_sum_est}.
 
 \end{proof}
 
This paper was partially written as part of the work of a research
group at the Sirius Mathematics Centre, and we are deeply grateful to
the Sirius Mathematics Centre for its warm hospitality.
 
 \section{Proof of Theorem \ref{full_reg_rate}}We prove the result for the sine-$\beta$ process. The proof in the discrete case is similar.

Consider the expression
\[
I_R(f) = R\bigg (\mathbb{E}_\beta\exp\left\{\sum_{x\in X}f(x/R) - \mathbb{E}_\beta\left[\sum_{x\in X}f(x/R)\right] \right\}- \exp\left\{\frac{2}{\beta}\int_0^\infty\omega\hat{f}(\omega\hat{f}(-\omega)d\omega\right\}\bigg).
\]
Theorem \ref{sine_beta_rate} gives the limit 
\begin{equation}\label{eq:limit_to_ext}
\lim_{R\to\infty}I_R(f) = -\sigma_1^{\mathbb{R}}(f)
\end{equation}
for $f\in H^2(\mathbb R)$. To prove Theorem \ref{full_reg_rate}, it suffices to show that this limit holds for $f\in H^1(\mathbb R)$. Proposition \ref{subgaussian} implies that $I_R(f+zh)$ is holomorphic in $z$ for any $f, h\in H^{1/2}(\mathbb{R})$, and Theorem 1.6 of \cite{G_25} gives the bound
\begin{equation}\label{eq:local_bound}
\lvert I_R(f)\rvert \le \frac{8}{\beta^2}e^{\frac{1}{\beta}\lVert f\rVert_{\dot{H}^{1/2}(\mathbb R)}^2}\lVert f \rVert_{\dot{H}^1(\mathbb R)}^2,
\end{equation}
which is uniform in $R$ and $f$. By the Newton-Leibniz formula, we have the equality
\[
I_R(f+h)-I_R(f) = \int_0^1\frac{d}{dt}I_R(f + th)dt \\= \int\limits_0^{\lVert h\rVert_{\dot{H}^1(\mathbb R)}+\lVert h\rVert_{\dot{H}^{1/2}(\mathbb R)}}\frac{d}{dt}I_R\left(f+t\frac{h}{\lVert h\rVert_{\dot{H}^1(\mathbb R)}+\lVert h\rVert_{\dot{H}^{1/2}(\mathbb R)}}\right)dt,
\]
which, by Cauchy's integral formula and the bound \eqref{eq:local_bound}, implies that, uniformly in $R$, the function $I_R(f)$ is Lipschitz in $f$ on the balls $\lVert f\rVert_{\dot{H}^1(\mathbb R)}+\lVert f\rVert_{\dot{H}^{1/2}(\mathbb R)} \le M$. This Lipschitz bound, uniform in $R$, and the continuity of $\sigma_1^{\mathbb R}(f)$ with respect to $\lVert f \rVert_{\dot{H}^1(\mathbb R)}+\lVert f \rVert_{\dot{H}^{1/2}(\mathbb R)}$ allow us to extend the equality \eqref{eq:limit_to_ext} by continuity to all of $H^1(\mathbb R)$.

 \section{Proof of Corollary \ref{lower_ks_estimate}}
 We say that a random variable $X$ is dominated by the Gaussian distribution $\mathcal{N}(\mu, \sigma^2)$ if, for all $t>\mu+\sigma^2$, we have
 \[
 \P(X\ge t)\le \frac{1}{\sqrt{2\pi}\sigma}\int_t^{+\infty}e^{-\frac{(t-\mu)^2}{2\sigma^2}}dt.
 \]
 \begin{proposition}\label{KS_lower_bound}
 If $X, Y$ are random variables dominated by the Gaussian distribution $\mathcal{N}(0, 1)$, then
 \[
 \abs*{\E e^X-\E e^Y}\le 4d_{KS}(X, Y) \exp\left(\frac{1}{\sqrt{d_{KS}(X, Y)}}\right).
 \]
 \end{proposition}
 \begin{proof}
 Indeed, if $d_{KS}(X, Y)\le \varepsilon$, then the sub-Gaussian property immediately gives
 \[
 \abs*{\E e^X-\E e^Y}\le 4\varepsilon \exp\left(\frac{1}{\sqrt{\varepsilon}}\right).
 \]
 \end{proof}

 The desired bound follows by applying Theorem \ref{full_reg_rate} to Proposition \ref{KS_lower_bound}. The sub-Gaussian property of the random variables in question follows from the next proposition, proved in \cite[Theorem 1.6]{G_25}.
 \begin{proposition}\label{subgaussian}
Let $\beta\le 2$. For every real-valued function $f\in H_{1/2}(\R)$, we have
 \[
 \E_\beta \exp\left(\sum_{x\in X}f(x) - \E \sum_{x\in X}f(x)\right) \le \exp\left(\frac{2}{\beta}\int_0^\infty \omega\hat{f}(\omega)\hat{f}(-\omega)\right).
 \]
 \end{proposition}
 Note that the exponent on the right-hand side of the inequality, evaluated at $f(\cdot/R)$, is independent of $R$.

\section{The asymptotic expansion in Theorem \ref{cbe_rate} and Jack measures}

\subsection{Notation and statement of the result}

Let $u\in \Lambda$ be a symmetric function. To a partition $\lambda$ we associate the collection of numbers $\{i-j\alpha\}_{(i, j)\in\lambda}$. By $u(\lambda)$ we mean the value of the function on this collection:
\[
u(\lambda) = u(i_1-\alpha j_1, i_2-\alpha j_2,\ldots, i_{\abs{\lambda}}-j_{\abs{\lambda}}\alpha).
\]
Let $h_m$ denote the complete homogeneous symmetric functions. We also introduce the following symmetric functions:
\begin{align*}
&H_{m, k}(x_1, \ldots, x_p) =\sum_{i_1<i_2<\ldots<i_k}h_m(x_{i_1}, \ldots, x_{i_k}),\\
&\mathcal{H}_k(x_1, \ldots, x_p) = \sum_{l=0}^k\left(\frac{\beta-2}{\beta}\right)^{k-l}H_{k, k-l}(x_1, \ldots, x_p).
\end{align*}
For a real-valued function $g$ of Sobolev regularity $1/2$, we define the Jack measure on partitions by
\[
\mathfrak{M}_\alpha(\lambda) = Z^{-1}\frac{\J{\lambda}(\rho_+)\J{\lambda}(\rho_-)}{\alsc{\J{\lambda}, \J{\lambda}}}, \quad Z = e^{\frac{1}{\beta}\normHT{1/2}{g}^2}.
\]
We also introduce the quantity
\[
\gamma_j^\T(g) = \alpha\sum_{j=1}^\infty j^{l+1}\hat{g}_j\hat{g}_{-j}
\]
obtained by applying the specializations $\rho_\pm$ to the series $\gamma_j$ in Proposition \ref{cauchy}. We denote the expectation of $\abs{\lambda}^j$ under the Jack measure by
\[
\mathcal{B}_j^\T(g) = B_j(\gamma_1^\T(g), \ldots, \gamma_j^\T(g)).
\]
Recall that we set $\beta=2/\alpha$ throughout.

\begin{theorem}\label{expansion}
Let $\beta \le 2$. For a real-valued function $g\in H_{l+1}(\T)$, we have the asymptotic expansion
\[
e^{-n\hat{f}_0-\frac{1}{\beta}\normHT{1/2}{f}^2}\E_{\beta}^n\left\{\prod_{j=1}^ne^{f(\theta_j)}\right\} = \sum_{k=0}^l \frac{1}{n^k}\E_{\mathfrak{M}_\alpha}\mathcal{H}_k + O\left(\frac{\mathcal{B}_{l+1}^\T(f)}{n^{l+1}}\right).
\]
\end{theorem}

We will use the following elementary estimate.
\begin{lemma}\label{coeff_asymp}
Let $\alpha\ge 1$. For partitions of length at most $n/2$, we have
\[
\A=\sum_{k=0}^l\frac{1}{n^k}\mathcal{H}_k(\lambda) + O_{\alpha, l}([\abs{\lambda}/n]^{l+1}).
\]
\end{lemma}

Let us show how Theorem \ref{expansion} follows from Lemma \ref{coeff_asymp}. Following the argument of Section \ref{cbe_proof}, we write the desired expectation as the sum of two contributions: the sum over short partitions, $Z_{\le n/2}$, and the sum over long partitions, $Z_{\ge n/2}$. The bound on the latter differs from \eqref{eq:high_est} only in the power of $\abs{\lambda}/n$ by which we multiply each summand. In particular, for an asymptotic expansion through order $n^{-l}$, we use the inequality
\[
Z_{\ge n/2} \le \frac{2^{l+1}}{n^{l+1}}\sum_{\lambda} \abs{\lambda}^{l+1}\frac{\abs{\J{\lambda}(\rho_-)\J{\lambda}(\rho_+)}}{\alsc{\J{\lambda}, \J{\lambda}}},
\]
where the right-hand side can be bounded in terms of the Fourier coefficients of $g$ by the general form of Proposition \ref{cauchy}. Specifically, we obtain
\[
Z_{\ge n/2} = O\left(\frac{\mathcal{B}_{l+1}^\T(f)}{n^{l+1}}\right).
\]

Next, we replace the coefficients $\A$ in the sum $Z_{\le n/2}$ by the expansion in Lemma \ref{coeff_asymp}. As before, the terms involving $O([\abs{\lambda}/n]^{l+1})$ contribute at most $\mathcal{B}_{l+1}^\T(f)/n^{l+1}$ by Proposition \ref{cauchy}.

To complete the proof, it remains to consider the sums involving the functions $\mathcal{H}_k$. These may be replaced by the sums over all partitions modulo the negligible contribution of the long partitions:
\[
\frac{1}{n^k}\sum_{l(\lambda)\le n/2} \mathcal{H}_k(\lambda)\frac{\abs{\J{\lambda}(\rho_-)\J{\lambda}(\rho_+)}}{\alsc{\J{\lambda}, \J{\lambda}}} = e^{\frac{1}{\beta}\normHT{1/2}{f}^2}\frac{1}{n^k}\E_{\mathfrak{M}_\alpha}\mathcal{H}_k - \frac{1}{n^k}\sum_{l(\lambda)> n/2} \mathcal{H}_k(\lambda)\frac{\abs{\J{\lambda}(\rho_-)\J{\lambda}(\rho_+)}}{\alsc{\J{\lambda}, \J{\lambda}}}.
\]
Indeed, the latter may be bounded in the same way as $Z_{\ge n/2}$. It suffices to observe that the polynomial $\mathcal{H}_k$ is homogeneous of degree $k$ and that the quantities $i-j\alpha$ are bounded in absolute value by $\alpha\abs{\lambda}$. Hence
\[
\frac{\mathcal{H}_k(\lambda)}{n^k} = O\left(\frac{\abs{\lambda}^k}{n^k}\right) = O\left(\frac{\abs{\lambda}^{l+1}}{n^{l+1}}\right), \quad \text{ if }\abs{\lambda}>n/2, k\le l+1.
\]
This proves Theorem \ref{expansion}.

\subsection{Proof of Lemma \ref{coeff_asymp}}
We need a more general form of the inequality \eqref{eq_coeff_est}. Write the expansion of the product into terms multilinear in $a$ as
\[
\A = \prod_{j=1}^{\abs{\lambda}}(1-a_j) = \sum_{k=0}^\infty (-1)^kS_k, \quad S_k = \sum_{i_1<i_2<\ldots<i_k}a_{i_1}\ldots a_{i_k}.
\]
Under the hypothesis of the lemma on the length of the partition, we then have
\[
\abs*{\A - \sum_{k=0}^l(-1)^kS_k} \le S_{l+1}\le\left(\frac{\abs{\lambda}}{n}\right)^{l+1}.
\]

We now expand the $k$-linear term. To do so, we substitute the identity
\[
\frac{1}{n+j\alpha-i} = \frac{1}{n}\sum_{m=0}^{l}\left(\frac{i-j\alpha}{n}\right)^m + O\left(\frac{1}{n+j\alpha-i}\left[\frac{i-j\alpha}{n}\right]^{l+1}\right)
\]
into the expression for the $k$-linear term to obtain
\begin{equation}\label{eq:prod_estimate}
S_k = \left(\frac{\alpha-1}{n}\right)^k\sum_{I^k\subset\lambda}\prod_{(i, j)\in I^k}\left[\sum_{m=0}^{l}\left(\frac{i-j\alpha}{n}\right)^m + O\left(\left[\frac{i-j\alpha}{n}\right]^{l+1}\right)\right].
\end{equation}
The outer sum runs over all $k$-element subsets $I^k$ of the Young diagram $\lambda$. For convenience, let $\{\omega_p\}_{p=1}^k$ denote the values of $i-j\alpha$, $(i,j)\in\lambda$, appearing in the product. Expanding the product, we obtain
\[
\prod_{p=1}^k\left[\sum_{m=0}^{l}\left(\frac{\omega_p}{n}\right)^m + O\left(\left[\frac{\omega_p}{n}\right]^{l+1}\right)\right] = \sum_{q=0}^l\frac{1}{n^q}h_q(\omega_1, \ldots, \omega_k) + O\left(\alpha^{(k-1)(l+1)}\left[\frac{i-j\alpha}{n}\right]^{l+1}\right)
\]
where, to isolate the terms of degree at most $l$ up to an error of order $1/n^{l+1}$, we have used the fact that $\abs{(i-\alpha j)/n}\le \alpha$ by the assumption on the length. Summing over all $k$-element subsets gives
\[
S_k = \left(\frac{\alpha-1}{n}\right)^k\sum_{q=0}^l\frac{1}{n^q}H_{q, k}(\lambda)+ O\left(\left[\frac{\abs{\lambda}}{n}\right]^{l+1}\right).
\]
Finally, summing over all $k$ completes the proof of Lemma \ref{coeff_asymp}.

\subsection{A consequence for the Sine-$\beta$ process}
We now introduce the scaling limit of the quantities $\mathcal{B}_k^\T$. The argument in the proof of Theorem \ref{sine_beta_rate} gives
\[
\lim_{n\to\infty}\frac{1}{n^j}\gamma_j^\T(f(n\cdot)) = \gamma_j^\R(f) = \alpha\int_0^\infty \omega^{j+1}\hat{f}(\omega)\hat{f}(-\omega)d\omega
\]
for any smooth function $f$ of compact support. The Bell polynomials are homogeneous in the sense that
\[
B_k(\lambda x_1, \ldots, \lambda^k x_k) = \lambda^k B_k(x_1, \ldots, x_k).
\]
Using the identities above, we define the following limit:
\[
\lim_{n\to\infty}\frac{1}{n^j}\mathcal{B}_j^\T(f(n\cdot)) = \lim_{n\to\infty}B_j\left(\frac{\gamma_1^\T(f(n\cdot))}{n}, \ldots, \frac{\gamma_j^\T(f(n\cdot))}{n^j}\right) = B_j(\gamma_1^\R(f), \ldots, \gamma_j^\R(f)) = \mathcal{B}_j^\R(f).
\]
\begin{theorem}\label{sine_expansion}
Let $f$ be a square-integrable real-valued function of Sobolev regularity $l+1$. Suppose that $\beta<2$. Then there exist coefficients $\sigma_j^\R(f)$ satisfying
\[
c\mathcal{B}_j^\R(f)\le\sigma_j^\R(f)\le C\mathcal{B}_j^\R(f)
\]
with constants independent of $f$, for which the following expansion holds:
\begin{equation*}
e^{-\frac{1}{\beta}\normHR{1/2}{f}^2}\E_\beta\left\{\exp\left(\sum_{x\in X}f(x/R) - \E_\beta\left[ \sum_{x\in X}f(x/R)\right]\right)\right\} = 1 + \sum_{j=1}^l (-1)^j\sigma_j^\R(f) + O(\mathcal{B}_{l+1}^\R(f)).
\end{equation*}
\end{theorem}
Following the proof of Theorem \ref{sine_beta_rate}, we will establish the expansion
\[
e^{-n\hat{f}_0-\frac{1}{\beta}\normHT{1/2}{f}^2}\E_{\beta}^n\left\{\prod_{j=1}^ne^{f(\theta_j)}\right\} = 1+\sum_{k=1}^l \frac{(-1)^k}{n^k}\sigma_k^\T(f) + O\left(\frac{\mathcal{B}_{l+1}^\T(f)}{n^{l+1}}\right),
\]
where
\[
c\mathcal{B}_j^\T(f)\le \sigma_j^\T(f)\le C\mathcal{B}_j^\T(f).
\]
Taking the scaling limit then gives the theorem for smooth functions of compact support. The result extends by continuity to all sufficiently regular functions.

We can modify the statement of Lemma \ref{coeff_asymp} slightly. Without expanding each term $S_k$ in \eqref{eq:prod_estimate}, we can bound the $k$-linear term as follows:
\[
c\left(\frac{\abs{\lambda}}{n}\right)^k \le S_k \le C\left(\frac{\abs{\lambda}}{n}\right)^k.
\]
In the expansion introduced above, set
\[
\sigma_k(f) = \sum_{l(\lambda)\le n/2}S_k\frac{\abs{\J{\lambda}(\rho_-)\J{\lambda}(\rho_+)}}{\alsc{\J{\lambda}, \J{\lambda}}}.
\]
Next, arguing as above, we obtain the estimate
\[
\frac{1}{n^k}\sum_{l(\lambda)\le n/2} \abs{\lambda}^k\frac{\abs{\J{\lambda}(\rho_-)\J{\lambda}(\rho_+)}}{\alsc{\J{\lambda}, \J{\lambda}}} = \frac{1}{n^k}\mathcal{B}_k^\T(f) + O\left(\frac{\mathcal{B}_{l+1}^\T(f)}{n^{l+1}}\right),
\]
which yields Theorem \ref{sine_expansion}.

\end{document}